\documentclass[a4paper,12pt]{article}
\usepackage[T2A]{fontenc}                      
\usepackage[cp1251]{inputenc}           
\usepackage[all]{xy}
\usepackage{amssymb}
\usepackage{cite}
\usepackage{cmap}
\usepackage{latexsym}
\usepackage{enumerate}
\usepackage{amsmath, amsthm, amscd, amsfonts, amssymb, graphicx, color}
\usepackage[left=2.5cm,right=2.5cm,top=2cm,bottom=2cm]{geometry}
\usepackage{indentfirst}
\usepackage{array}
\usepackage{bm}
\usepackage{float}

\usepackage{wrapfig}

\usepackage{authblk}
\usepackage{enumitem}

\newtheorem{definition}{Definition}
\newtheorem{problem}{Problem}

\newtheorem{theorem}{Theorem} 
    
\newtheorem{lemma}{Lemma}[section]         
\newtheorem{corollary}{Corollary}

\usepackage[colorlinks=true, linkcolor=blue, citecolor=blue, urlcolor=blue]{hyperref}

\title{Totally colored $(F, \varphi)$-irregular graphs}

\author{Tatiana~Dovzhenok}

\affil{\small Research laboratory ``Mathematics of hybrid intelligence systems'', \\ Francisk Skorina Gomel State University, Gomel, 246028, Belarus}

\date{}

\begin{document}
	\maketitle
	\begin{abstract}
		Let $(F, \varphi)$ and $(G, \chi)$ be two undirected graphs---or two oriented graphs---equipped with arbitrary total $\mathcal{C}$-colorings, that is, simultaneous assignments of colors from a palette~$\mathcal{C}$ to vertices and edges (or arcs). The \emph{$(F, \varphi)$-degree} of a vertex~$v \in V(G)$ in~$(G, \chi)$ is the number of subgraphs of~$(G, \chi)$ containing~$v$ that are color-isomorphic to~$(F, \varphi)$. We say that $(G, \chi)$ is \emph{$(F, \varphi)$-irregular} if all vertices of~$G$ have pairwise distinct $(F, \varphi)$-degrees. Extending the classical theory of $F$-irregular graphs to this colored setting, we prove that for every integer~$n \ge 3$ and every total $\mathcal{C}$-coloring~$\varphi$ of the complete graph~$K_n$ (respectively, a tournament~$T$ of order~$n$), there exist infinitely many pairwise non-isomorphic $(K_n, \varphi)$-irregular totally $\mathcal{C}$-colored graphs (respectively, $(T, \varphi)$-irregular totally $\mathcal{C}$-colored oriented graphs). Finally, we formulate open problems concerning $(F, \varphi)$-irregularity for general graphs and oriented graphs.
	\smallskip
	
	\noindent\textbf{Keywords:} $F$-irregular graph; $(F, \varphi)$-irregular graph; $F$-degree; $(F, \varphi)$-degree; total coloring; complete graph; tournament; oriented graph.
	\smallskip
	
	\noindent\textbf{MSC 2020:} 05C07, 05C15, 05C20, 05C60.
\end{abstract}

\section{Introduction}
In this paper, we introduce the concept of totally colored \emph{$(F, \varphi)$-irregular} graphs and oriented graphs. While classical vertex-distinguishing coloring problems (such as those concerning irregularity strength~\cite{Chartrand1988_strength}, vertex-distinguishing proper edge colorings~\cite{Burris1997}, the $1$-$2$-$3$ conjecture~\cite{Karonski2004}, or irregular vertex colorings~\cite{Radcliffe2006}; see also~\cite{Ali2021}) separate vertices using local color invariants of incident edges or neighborhoods, we consider a structural invariant based on prescribed subgraphs. Specifically, given two totally colored graphs or oriented graphs~$(F, \varphi)$ and~$(G, \chi)$ of the same type, we assign to each vertex of~$G$ the number of subgraphs of~$(G, \chi)$ containing it that are color-isomorphic to~$(F, \varphi)$; when all vertices of~$G$ receive pairwise distinct numbers, $(G, \chi)$ is called \emph{$(F, \varphi)$-irregular}.

This notion directly generalizes classical \emph{$F$-irregular} graphs (Chartrand et al.~\cite{Chartrand1987}), in which any two distinct vertices belong to a different number of subgraphs isomorphic to a fixed graph~$F$. When $F$ is a connected undirected graph of order at least~$3$, the existence of infinitely many $F$-irregular graphs was conjectured and proved for $2$-connected graphs of minimum degree~$2$ in~\cite{Dovzhenok2024_BSU}, established for graphs of diameter~$2$ in~\cite{Dovzhenok2026_MZ}, and subsequently proved in full generality~\cite{DovzhenokFiluta2026_strong} (see also~\cite{Schreib2026} for non-complete graphs and~\cite{Zhang2026} for non-star graphs via regular constructions). Disconnected graphs admitting infinitely many $F$-irregular graphs were also characterized~\cite{Dovzhenok2026_disc}, and infinitely many $F$-irregular oriented graphs were shown to exist when~$F$ is a directed cycle or a tournament~\cite{Dovzhenok2026_Cn, Dovzhenok2026_tourn}.

Here we initiate the systematic study of $(F, \varphi)$-irregularity by settling the analogous existence question for totally colored complete graphs and tournaments.

Throughout this paper, we consider finite simple undirected graphs and finite oriented graphs (i.e., simple digraphs without antiparallel arcs). To treat both settings uniformly, let $G = (V, E)$ denote either an undirected graph or an oriented graph (hereafter simply a \emph{graph}), where $V = V(G)$ is the vertex set and $E = E(G)$ is the edge set (or arc set, respectively). For brevity, we write $uv$ to denote an edge $\{u, v\}$ or an arc $(u, v)$ (depending on whether $G$ is undirected or oriented). By a \emph{subgraph} of~$G$ we mean any (not necessarily induced) graph~$F'$ of the same type satisfying $V(F') \subseteq V(G)$ and $E(F') \subseteq E(G)$.

For two graphs~$F$ and~$G$ of the same type, an \emph{$F$-subgraph} of~$G$ is a subgraph of~$G$ isomorphic to~$F$. The \emph{$F$-degree} of a vertex~$v$ in~$G$, denoted by $\deg_G(v; F)$, is the number of $F$-subgraphs of~$G$ containing~$v$. A graph~$G$ is called \emph{$F$-irregular} if $\deg_G(u; F) \neq \deg_G(v; F)$ for all distinct $u, v \in V(G)$.

Let $\mathcal{C}$ be a non-empty set of colors (a \emph{palette}). A \emph{totally $\mathcal{C}$-colored graph} is a pair $(G, \chi)$ consisting of a graph~$G$ and an arbitrary (not necessarily proper) total coloring $\chi \colon V(G) \cup E(G) \to \mathcal{C}$; any subgraph~$F'$ of~$G$ inherits the coloring from~$\chi$ and is regarded as a \emph{totally $\mathcal{C}$-colored subgraph} of~$(G, \chi)$. Two totally $\mathcal{C}$-colored graphs $(F_1, \varphi_1)$ and $(F_2, \varphi_2)$ of the same type are \emph{color-isomorphic} if there exists a graph isomorphism $f \colon V(F_1) \to V(F_2)$ preserving all vertex and edge (or arc) colors, i.e., $\varphi_2(f(v)) = \varphi_1(v)$ for every $v \in V(F_1)$ and $\varphi_2(f(u)f(v)) = \varphi_1(uv)$ for every $uv \in E(F_1)$.

For two totally $\mathcal{C}$-colored graphs $(F, \varphi)$ and $(G, \chi)$ of the same type, an \emph{$(F, \varphi)$-subgraph} of~$(G, \chi)$ is a totally $\mathcal{C}$-colored subgraph of~$(G, \chi)$ that is color-isomorphic to~$(F, \varphi)$. The \emph{\mbox{$(F, \varphi)$-degree}} of a vertex~$v$ in~$(G, \chi)$, denoted by $\deg_{(G,\chi)}(v; F, \varphi)$, is the number of \mbox{$(F, \varphi)$-subgraphs} of~$(G, \chi)$ containing~$v$. A totally $\mathcal{C}$-colored graph~$(G, \chi)$ is called \mbox{\emph{$(F, \varphi)$-irregular}} if all vertices of~$G$ have pairwise distinct $(F, \varphi)$-degrees; that is,
\[
\deg_{(G,\chi)}(u; F, \varphi) \neq \deg_{(G,\chi)}(v; F, \varphi) \quad \text{for all distinct } u, v \in V(G).
\]

\begin{theorem}\label{thm:colored_Kn}
	Let $n \ge 3$ be an integer and let $\mathcal{C}$ be a color palette. For every total \mbox{$\mathcal{C}$-coloring} $\varphi \colon V(K_n) \cup E(K_n) \to \mathcal{C}$ of the complete graph~$K_n$, there exist infinitely many pairwise non-isomorphic $(K_n, \varphi)$-irregular totally $\mathcal{C}$-colored undirected graphs.
\end{theorem}

\begin{theorem}\label{thm:colored_tournament}
	Let $n \ge 3$ be an integer and let $\mathcal{C}$ be a color palette. For every tournament~$T$ of order~$n$ and every total $\mathcal{C}$-coloring $\varphi \colon V(T) \cup E(T) \to \mathcal{C}$, there exist infinitely many pairwise non-isomorphic $(T, \varphi)$-irregular totally $\mathcal{C}$-colored oriented graphs.
\end{theorem}

Purely edge-colored (or arc-colored) and purely vertex-colored graphs can be viewed as totally colored graphs whose coloring is constant on vertices or on edges and arcs, respectively (with \emph{$(F, \varphi_E)$-irregularity} and \emph{$(F, \varphi_V)$-irregularity} defined analogously). Since our constructions below use only colors already present in~$(F, \varphi)$, we obtain the following immediate consequence.

\begin{corollary}\label{cor:special_cases}
	Let $\mathcal{C}$ be a color palette, and let $F$ be either a complete graph or a tournament of order at least~$3$. Then for every edge-coloring (or arc-coloring) $\varphi_E \colon E(F) \to \mathcal{C}$ and every vertex-coloring $\varphi_V \colon V(F) \to \mathcal{C}$, there exist infinitely many pairwise non-isomorphic $(F, \varphi_E)$-irregular edge-colored (or arc-colored) graphs and infinitely many pairwise non-isomorphic $(F, \varphi_V)$-irregular vertex-colored graphs of the same type as~$F$.
\end{corollary}

The rest of the paper is organized as follows. Section~\ref{sec:n_ge_4} proves Theorems~\ref{thm:colored_Kn} and~\ref{thm:colored_tournament} for~$n \ge 4$, while Section~\ref{sec:n_eq_3} resolves the case~$n = 3$. Finally, Section~\ref{sec:concluding} presents open problems for general graphs and oriented graphs.

\section{Proofs of the main results for $n \ge 4$} \label{sec:n_ge_4}

To establish Theorems~\ref{thm:colored_Kn} and~\ref{thm:colored_tournament} for~$n \ge 4$, we equip the vertex-cloning construction of $T$-irregular oriented graphs from~\cite{Dovzhenok2026_tourn} with a natural total coloring inherited from~$(T, \varphi)$.

\subsection{The main condition}

\begin{definition}
	Let $n \ge 4$ be an integer. An ordered $(n-1)$-tuple of prime numbers $\bar{p} = (p_1, p_2, \dots, p_{n-1})$ satisfies the \emph{main condition} if
	\begin{equation} \label{eq:main}
		p_1 > \max(6, n), \quad p_{i+1} > 3p_i \quad \text{for all } 1 \le i \le n-2, \quad \text{and} \quad p_{n-1} < 6p_{n-2}.
	\end{equation}
\end{definition}

\begin{lemma}[{\cite[Lemma~1]{Dovzhenok2026_tourn}}] \label{lem:primes}
	For every integer~$n \ge 4$, there exist infinitely many ordered $(n-1)$-tuples of prime numbers $\bar{p} = (p_1, p_2, \dots, p_{n-1})$ that satisfy the main condition and have pairwise distinct sums $\sum_{j=1}^{n-1} p_j$.
\end{lemma}

\subsection{Construction of $(D(T, \bar{p}), \chi)$}
\label{subsec:D}

Let $\mathcal{C}$ be a color palette, and let $T$ be a tournament of order~$n \ge 4$ with a total \mbox{$\mathcal{C}$-coloring} $\varphi \colon V(T) \cup E(T) \to \mathcal{C}$. Up to relabeling, assume that $V(T) = \{1, 2, \dots, n\}$. Fix an ordered $(n-1)$-tuple of prime numbers $\bar{p} = (p_1, p_2, \dots, p_{n-1})$ satisfying~\eqref{eq:main}, and set $S = \sum_{j=1}^{n-1} p_j$.
We construct an oriented graph $D = D(T, \bar{p})$ by assigning to each vertex~$v \in V(D)$ a unique \emph{prototype} $\pi(v) \in V(T)$ (calling $v$ a \emph{clone} of~$\pi(v)$). Specifically,
\[
V(D) = \left( \bigcup_{i=1}^{n-1} A_i \right) \cup \left( \bigcup_{i=1}^{n-1} B_i \right) \cup \{c\},
\]
where the sets $A_1, \dots, A_{n-1}$, $B_1, \dots, B_{n-1}$, and $\{c\}$ are pairwise disjoint and defined as follows:
\begin{itemize}
	\item $A_i = \{a_{i,1}, a_{i,2}, \dots, a_{i,p_i}\}$ consists of $p_i$ clones of vertex~$i$ ($\pi(a_{i,j}) = i$);
	\item $B_i = \{b_{i,1}, b_{i,2}, \dots, b_{i,p_i-1}\}$ consists of $p_i - 1$ clones of vertex~$n$ ($\pi(b_{i,m}) = n$);
	\item $c$ is a clone of vertex~$n$ ($\pi(c) = n$).
\end{itemize}

For any two vertices $u, v \in V(D)$ with $\pi(u) \neq \pi(v)$, let $(u, v)^*$ denote the ordered pair $(u, v)$ if $\pi(u)\pi(v) \in E(T)$, and $(v, u)$ otherwise. Clones of the same prototype are non-adjacent in~$D$, and the arc set of~$D$ is given by
\[
E(D) = \left( \bigcup_{i=1}^{n-1} E_i \right) \cup \left( \bigcup_{i=1}^{n-2} \bigcup_{k=i+1}^{n-1} E_{i,k} \right) \cup X,
\]
\vspace{-4mm}
where
\vspace{-2mm}
\begin{align*}
	E_i &= \bigl\{ (a_{i,j}, b_{i,m})^* \bigm| 1 \le m < j \le p_i \bigr\}, \\[1mm]
	E_{i,k} &= \bigl\{ (a_{i,j}, a_{k,l})^* \bigm| 1 \le j \le p_i,\ 1 \le l \le p_k \bigr\} \\
	&\quad \cup \bigl\{ (a_{i,j}, b_{k,m})^* \bigm| 1 \le j \le p_i,\ 1 \le m \le p_k - 1 \bigr\} \\
	&\quad \cup \bigl\{ (b_{i,j}, a_{k,m})^* \bigm| 1 \le j \le p_i - 1,\ 1 \le m \le p_k \bigr\}, \\[1mm]
	X &= \bigl\{ (a_{i,1}, c)^* \bigm| 1 \le i \le n - 2 \bigr\} \cup \bigl\{ (a_{n-1,j}, c)^* \bigm| 1 \le j \le p_{n-1} \bigr\}.
\end{align*}

Finally, we complete the construction of~$(D(T, \bar{p}), \chi)$ by equipping $D = D(T, \bar{p})$ with a total $\mathcal{C}$-coloring $\chi \colon V(D) \cup E(D) \to \mathcal{C}$ inherited from~$(T, \varphi)$:
\[
\chi(v) = \varphi(\pi(v)) \quad \text{for all } v \in V(D), \quad \text{and} \quad \chi(uv) = \varphi\bigl(\pi(u)\pi(v)\bigr) \quad \text{for all } uv \in E(D).
\]

\begin{figure}[ht]
	\centering
	\includegraphics[width=10cm]{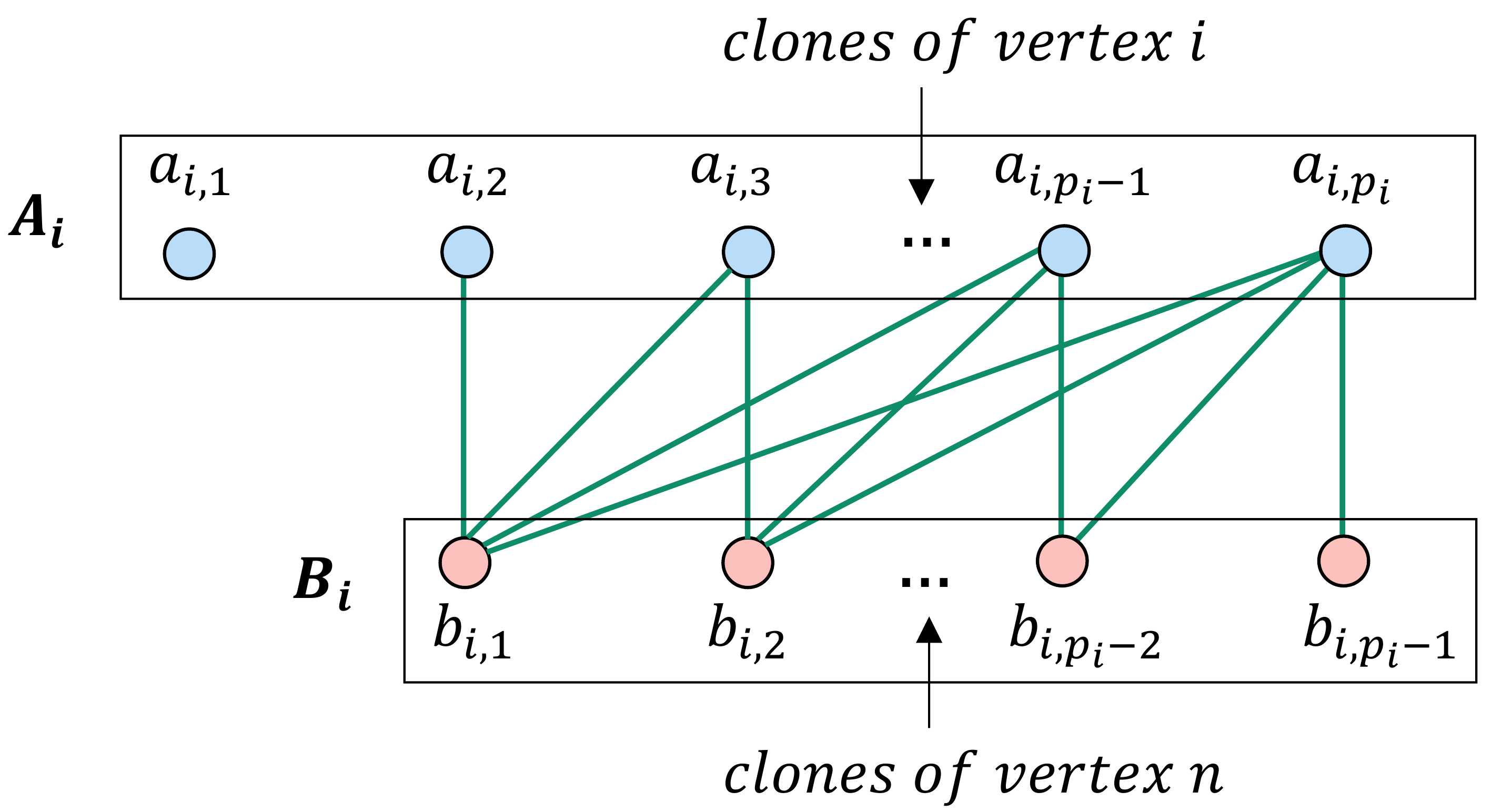}
	\caption{\small Internal structure of block~$i$ in~$(D(T, \bar{p}), \chi)$ (arc orientations omitted). Vertex colors, arc colors, and orientations are inherited from the prototypes~$i$ and~$n$ in~$(T, \varphi)$.}
	\label{fig1}
\end{figure}

\begin{figure}[ht]
	\centering
	\includegraphics[width=14cm]{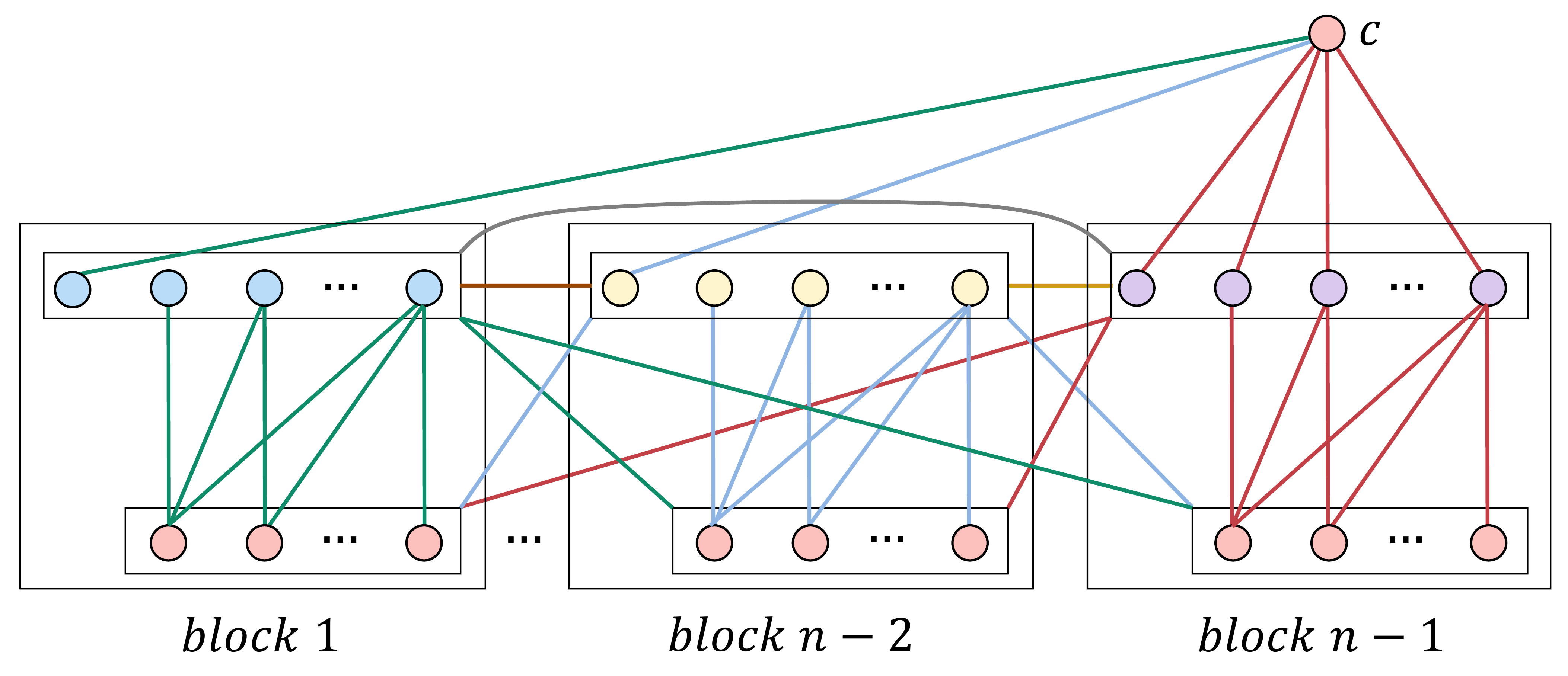}
	\caption{\small Global layout of~$(D(T, \bar{p}), \chi)$ for a representative coloring~$\varphi$ of~$T$ (arc orientations omitted; lines between boxes denote complete bipartite connections). Colors and arc orientations are inherited from~$(T, \varphi)$.}
	\label{fig2}
\end{figure}

Clearly, $|V(D)| = 2S - n + 2$. Figures~\ref{fig1} and~\ref{fig2} show the internal structure of the subgraph induced by $A_i \cup B_i$ (referred to as \emph{block~$i$}) and the global layout of~$(D(T, \bar{p}), \chi)$.

\subsection{Proofs of Theorems~\ref{thm:colored_Kn} and~\ref{thm:colored_tournament} for $n \ge 4$}

\begin{lemma} \label{lem:colored_lift}
	Let $\mathcal{C}$ be a color palette and let $T$ be a tournament of order~$n \ge 4$ with a total \mbox{$\mathcal{C}$-coloring} ${\varphi \colon V(T) \cup E(T) \to \mathcal{C}}$. For the totally $\mathcal{C}$-colored oriented graph $(D, \chi)$ constructed in Subsection~\ref{subsec:D}, we have
	$\deg_{(D,\chi)}(v; T, \varphi) = \deg_D(v; T)$ for all $v \in V(D)$.
\end{lemma}

\begin{proof}
	Since $T$ is a tournament of order~$n$ and clones of the same prototype are non-adjacent in~$D$, any~$n$ pairwise adjacent vertices in~$D$ are clones of the~$n$ distinct vertices of~$T$. Because vertex and arc colors as well as arc orientations in~$(D, \chi)$ are inherited from~$(T, \varphi)$, these~$n$ vertices induce a $T$-subgraph in~$D$ and a $(T, \varphi)$-subgraph in~$(D, \chi)$. On the other hand, every $T$-subgraph of~$D$ and every $(T, \varphi)$-subgraph of~$(D, \chi)$ is induced by~$n$ pairwise adjacent vertices in~$D$. Hence, for every vertex~$v \in V(D)$, both $\deg_{(D,\chi)}(v; T, \varphi)$ and $\deg_D(v; T)$ equal the number of $n$-vertex sets of pairwise adjacent vertices in~$D$ containing~$v$.
\end{proof}

\begin{proof}[Proof of Theorem~\ref{thm:colored_tournament} for $n \ge 4$]
	Let $\bar{p} = (p_1, \dots, p_{n-1})$ be any ordered $(n-1)$-tuple of prime numbers satisfying~\eqref{eq:main}, and let $(D, \chi)$ be the totally $\mathcal{C}$-colored oriented graph constructed in Subsection~\ref{subsec:D}. By~\cite[Theorem~2]{Dovzhenok2026_tourn}, $D$ is $T$-irregular. Together with Lemma~\ref{lem:colored_lift}, this implies that $(D, \chi)$ is $(T, \varphi)$-irregular. By Lemma~\ref{lem:primes}, there exist infinitely many such tuples~$\bar{p}$ with pairwise distinct sums~$S = \sum_{j=1}^{n-1} p_j$. Since each resulting graph~$(D, \chi)$ has order~$2S - n + 2$, these graphs are pairwise non-isomorphic.
\end{proof}

\begin{proof}[Proof of Theorem~\ref{thm:colored_Kn} for $n \ge 4$]
	Assigning an arbitrary orientation to each edge of~$(K_n, \varphi)$ gives a totally $\mathcal{C}$-colored tournament~$(T, \tilde{\varphi})$. As established in the proof of Theorem~\ref{thm:colored_tournament} for $n \ge 4$, the construction in Subsection~\ref{subsec:D} produces infinitely many $(T, \tilde{\varphi})$-irregular totally $\mathcal{C}$-colored oriented graphs $(D, \chi)$ of pairwise distinct orders. From each of them, we obtain a totally $\mathcal{C}$-colored undirected graph~$(G, \chi)$ by replacing every arc with an undirected edge of the same color. Since clones of the same prototype are non-adjacent in~$G$, the vertices of any $(K_n, \varphi)$-subgraph of~$(G, \chi)$ are clones of the~$n$ distinct vertices of~$T$; by construction of~$(D, \chi)$, these~$n$ vertices induce a $(T, \tilde{\varphi})$-subgraph in~$(D, \chi)$. Conversely, forgetting the arc orientations of any $(T, \tilde{\varphi})$-subgraph of~$(D, \chi)$ yields a $(K_n, \varphi)$-subgraph of~$(G, \chi)$. Consequently, $\deg_{(G,\chi)}(v; K_n, \varphi) = \deg_{(D,\chi)}(v; T, \tilde{\varphi})$ for all~$v \in V(G)$, so $(G, \chi)$ is $(K_n, \varphi)$-irregular. Since these graphs have pairwise distinct orders, they are pairwise non-isomorphic.
\end{proof}

\section{Proofs of the main results for $n = 3$} \label{sec:n_eq_3}

\subsection{Construction of $(D_3(T, p), \chi)$} \label{subsec:D3}

Let $\mathcal{C}$ be a color palette, and let $T$ be a tournament of order~$3$ with a total \mbox{$\mathcal{C}$-coloring} $\varphi \colon V(T) \cup E(T) \to \mathcal{C}$. Up to relabeling, assume that $V(T) = \{1, 2, 3\}$. Fix any prime number $p \ge 13$ such that $p \equiv 3 \pmod{5}$. We construct an oriented graph $D_3 = D_3(T, p)$ by assigning to each vertex~$v \in V(D_3)$ a unique prototype $\pi(v) \in \{1, 2, 3\}$ and calling $v$ a \emph{clone} of~$\pi(v)$. Specifically,
\[
V(D_3) = A_1 \cup B_1 \cup A_2 \cup B_2 \cup \{c, d\},
\]
where the sets $A_1, B_1, A_2, B_2$, and $\{c, d\}$ are pairwise disjoint and defined as follows:
\begin{itemize}
	\item $A_1 = \{a_{1,1}, a_{1,2}, \dots, a_{1,5}\}$ consists of $5$ clones of vertex~$1$ ($\pi(a_{1,j}) = 1$);
	\item $B_1 = \{b_{1,1}, b_{1,2}, b_{1,3}, b_{1,4}\}$ consists of $4$ clones of vertex~$3$ ($\pi(b_{1,m}) = 3$);
	\item $A_2 = \{a_{2,1}, a_{2,2}, \dots, a_{2,p}\}$ consists of $p$ clones of vertex~$2$ ($\pi(a_{2,j}) = 2$);
	\item $B_2 = \{b_{2,1}, b_{2,2}, \dots, b_{2,p-1}\}$ consists of $p - 1$ clones of vertex~$3$ ($\pi(b_{2,m}) = 3$);
	\item $c$ is a clone of vertex~$3$ ($\pi(c) = 3$), and $d$ is a clone of vertex~$1$ ($\pi(d) = 1$).
\end{itemize}

For any two vertices $u, v \in V(D_3)$ with $\pi(u) \neq \pi(v)$, let $(u, v)^*$ denote the ordered pair $(u, v)$ if $\pi(u)\pi(v) \in E(T)$, and $(v, u)$ otherwise. Clones of the same prototype are non-adjacent in~$D_3$. Set $k = (2p - 6)/5$; since $p \equiv 3 \pmod{5}$ and $p \ge 13$, $k$ is an integer satisfying $4 \le k < p-1$. The arc set of~$D_3$ is given by
\[
E(D_3) = E_1 \cup E_2 \cup E_{1,2} \cup X_3,
\vspace{-3pt}
\]
where
\begin{align*}
	E_1 &= \bigl\{ (a_{1,j}, b_{1,m})^* \bigm| 1 \le m < j \le 5 \bigr\}, \quad 
	E_2 = \bigl\{ (a_{2,j}, b_{2,m})^* \bigm| 1 \le m < j \le p \bigr\}, \\[1mm]
	E_{1,2} &= \bigl\{ (a_{1,j}, a_{2,l})^* \bigm| 1 \le j \le 5,\ 1 \le l \le p \bigr\} \\
	&\quad \cup \bigl\{ (a_{1,j}, b_{2,m})^* \bigm| 1 \le j \le 5,\ 1 \le m \le p - 1 \bigr\} \\
	&\quad \cup \bigl\{ (b_{1,j}, a_{2,m})^* \bigm| 1 \le j \le 4,\ 1 \le m \le p \bigr\}, \\[1mm]
	X_3 &= \bigl\{ (a_{1,5}, c)^* \bigr\} \cup \bigl\{ (a_{2,j}, c)^* \bigm| 1 \le j \le p \bigr\} \cup \bigl\{ (d, c)^*,\, (d, a_{2,k})^* \bigr\}.
\end{align*}

Finally, we complete the construction of~$(D_3(T, p), \chi)$ by equipping $D_3$ with a total $\mathcal{C}$-coloring $\chi \colon V(D_3) \cup E(D_3) \to \mathcal{C}$ inherited from~$(T, \varphi)$:
\[
\chi(v) = \varphi(\pi(v)) \quad \text{for all } v \in V(D_3), \quad \text{and} \quad \chi(uv) = \varphi\bigl(\pi(u)\pi(v)\bigr) \quad \text{for all } uv \in E(D_3).
\]

\begin{figure}[ht]
	\centering
	\includegraphics[width=15cm]{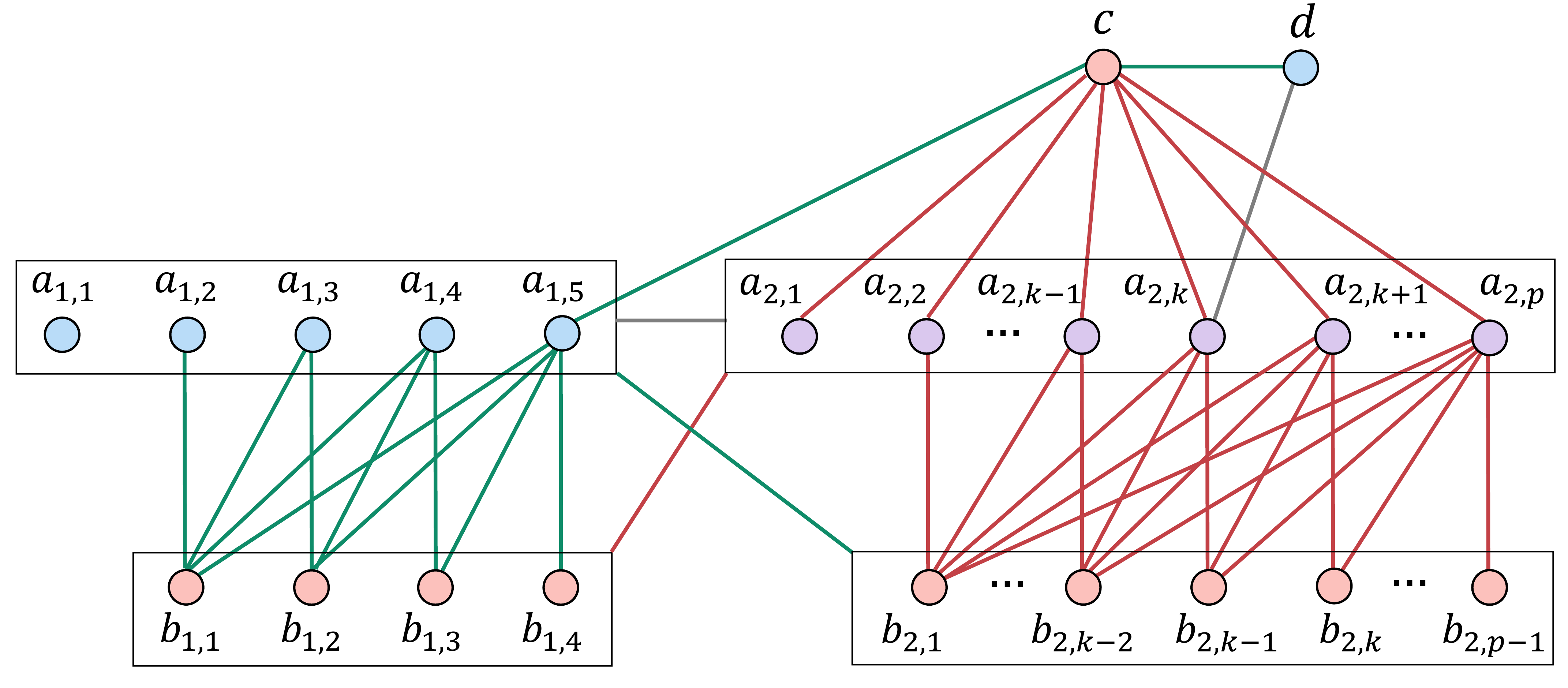}
	\caption{\small Structure of~$(D_3(T, p), \chi)$ for a representative coloring~$\varphi$ of~$T$ (arc orientations omitted; lines between boxes denote complete bipartite connections). Colors and arc orientations are inherited from~$(T, \varphi)$.}
	\label{fig3}
\end{figure}

\newpage
Clearly, $|V(D_3)| = 2p + 10$. Figure~\ref{fig3} shows the structure of~$(D_3(T, p), \chi)$.

\subsection{Irregularity of $(D_3(T, p), \chi)$}

\begin{lemma} \label{lem:n3_irregular}
	Let $\mathcal{C}$ be a color palette, and let $T$ be a tournament of order~$3$ equipped with a total \mbox{$\mathcal{C}$-coloring} ${\varphi \colon V(T) \cup E(T) \to \mathcal{C}}$. For every prime number $p \ge 13$ with $p \equiv 3 \pmod{5}$, the totally $\mathcal{C}$-colored oriented graph $(D_3(T, p), \chi)$ constructed in Subsection~\ref{subsec:D3} is $(T, \varphi)$-irregular.
\end{lemma}

\begin{proof}
	Since clones of the same prototype are non-adjacent in~$D_3 = D_3(T, p)$, every triangle in the underlying undirected graph~$G_3$ of~$D_3$ consists of one clone of each of the vertices~$1, 2, 3$ of~$T$. Because vertex and arc colors as well as arc orientations in~$(D_3, \chi)$ are inherited from~$(T, \varphi)$, a subgraph of~$(D_3, \chi)$ is a $(T, \varphi)$-subgraph if and only if its underlying graph is a triangle in~$G_3$. Consequently, for every vertex~$v \in V(D_3)$, its $(T, \varphi)$-degree equals the number of triangles in~$G_3$ containing~$v$.
	\smallskip
	
	Denote this number by $f(c)$, $f(d)$, $f(i,j)$, and $g(i,m)$ for $v = c$, $d$, $a_{i,j}$, and $b_{i,m}$, respectively. Write $uvw$ for the triangle with vertices $u, v, w$. Since every triangle in~$G_3$ contains one vertex from each of the sets $A_1 \cup \{d\}$, $A_2$, and $B_1 \cup B_2 \cup \{c\}$, it follows directly from the definition of~$E(D_3)$ that all triangles in~$G_3$ fall into four types:
	\begin{enumerate}
		\item[(T1)] $a_{1,j} a_{2,l} b_{1,m}$ with $1 \le m < j \le 5$ and $1 \le l \le p$;
		\item[(T2)] $a_{1,j} a_{2,l} b_{2,m}$ with $1 \le j \le 5$ and $1 \le m < l \le p$;
		\item[(T3)] $a_{1,5} a_{2,l} c$ with $1 \le l \le p$;
		\item[(T4)] the single triangle $d a_{2,k} c$.
	\end{enumerate}
	Counting the triangles of types~(T1)--(T4) containing each vertex immediately gives:
	\begin{itemize}
		\item Vertex~$d$ belongs only to the triangle of type~(T4), so $f(d) = 1$.
		\item Vertex~$c$ belongs to $p$~triangles of type~(T3) and to the triangle of type~(T4), so $f(c) = p + 1$.
		\item Each vertex~$a_{1,j}$ ($1 \le j \le 5$) belongs to $(j - 1)p$ triangles of type~(T1) and to $\frac{p(p-1)}{2}$ triangles of type~(T2), while $a_{1,5}$ additionally belongs to $p$~triangles of type~(T3); hence
		\[
		f(1, j) = \frac{p(p-1)}{2} + (j - 1)p = \frac{p^2 + (2j - 3)p}{2} \quad (1 \le j \le 4), \quad f(1, 5) = \frac{p^2 + 9p}{2}.
		\]
		\item Each vertex~$b_{1,m}$ ($1 \le m \le 4$) belongs only to triangles of type~(T1), yielding $g(1, m) = (5 - m)p$.
		\item Each vertex~$a_{2,l}$ ($1 \le l \le p$) belongs to $10$ triangles of type~(T1), to $5(l - 1)$ triangles of type~(T2), and to one triangle of type~(T3), while $a_{2,k}$ additionally belongs to the triangle of type~(T4); thus,
		\[
		f(2, l) = 5l + 6 \quad (l \neq k), \qquad f(2, k) = 5k + 7 = 2p + 1.
		\]
		\item Each vertex~$b_{2,m}$ ($1 \le m \le p - 1$) belongs only to triangles of type~(T2), giving $g(2, m) = 5(p - m)$.
	\end{itemize}
	
	We now verify that all $2p + 10$ values are pairwise distinct for every prime $p \ge 13$ with $p \equiv 3 \pmod{5}$. First, note that $f(d) = 1$ is strictly smaller than every other triangle count in~$G_3$, whereas the values $f(1,1) < f(1,2) < f(1,3) < f(1,4) < f(1,5)$ are strictly increasing and even the smallest satisfies
	\[
	f(1,1) = \frac{p^2 - p}{2} > 5p + 6 = \max_{1 \le l \le p} f(2, l) \qquad \text{for all } p \ge 13.
	\]
	Since $5p + 6$ also exceeds all remaining values, each $f(1, j)$ ($1 \le j \le 5$) is strictly larger than every other triangle count in~$G_3$.
	\smallskip
	
	Since $p \equiv 3 \pmod{5}$, reducing the remaining $2p + 4$ values modulo~$5$ partitions them into distinct residue classes:
\begin{alignat*}{2}
	g(2, m) &= \rlap{$5(p - m) \equiv 0 \pmod{5} \quad (1 \le m \le p-1);$} && \\
	f(2, l) &= 5l + 6 \equiv 1 \pmod{5} \quad (l \neq k), &\quad g(1, 3) &= 2p \equiv 1 \pmod{5}; \\
	g(1, 1) &= 4p \equiv 2 \pmod{5}, &\quad f(2, k) &= 2p + 1 \equiv 2 \pmod{5}; \\
	g(1, 4) &= p \equiv 3 \pmod{5}; && \\
	g(1, 2) &= 3p \equiv 4 \pmod{5}, &\quad f(c) &= p + 1 \equiv 4 \pmod{5}.
\end{alignat*}

	Within each residue class modulo~$5$, all listed values are pairwise distinct:
	\begin{itemize}
		\item in class~$0 \pmod{5}$, $g(2, m) = 5(p - m)$ decreases strictly with~$m$;
		\item in class~$1 \pmod{5}$, $f(2, l) = 5l + 6$ increases strictly with~$l$, and $g(1, 3) = 2p = 5k + 6$ differs from all $f(2, l)$ with $l \neq k$;
		\item in class~$2 \pmod{5}$, $g(1, 1) = 4p > 2p + 1 = f(2, k)$;
		\item class~$3 \pmod{5}$ contains the single value $g(1, 4) = p$;
		\item in class~$4 \pmod{5}$, $g(1, 2) = 3p > p + 1 = f(c)$.
	\end{itemize}
	Therefore, all vertices of~$(D_3(T, p), \chi)$ have pairwise distinct $(T, \varphi)$-degrees.
	\end{proof}

\begin{proof}[Proof of Theorem~\ref{thm:colored_tournament} for $n = 3$]
	By Dirichlet's theorem on arithmetic progressions, there exist infinitely many prime numbers $p \ge 13$ with $p \equiv 3 \pmod{5}$. For each such prime number~$p$, the totally $\mathcal{C}$-colored oriented graph $(D_3(T, p), \chi)$ constructed in Subsection~\ref{subsec:D3} has order~$2p + 10$ and is $(T, \varphi)$-irregular by Lemma~\ref{lem:n3_irregular}. Since distinct prime numbers~$p$ yield graphs of distinct orders~$2p + 10$, the resulting graphs $(D_3(T, p), \chi)$ are pairwise non-isomorphic, completing the proof.
\end{proof}

\begin{proof}[Proof of Theorem~\ref{thm:colored_Kn} for $n = 3$]
	Assigning an arbitrary orientation to each edge of~$(K_3, \varphi)$ gives a totally $\mathcal{C}$-colored tournament~$(T, \tilde{\varphi})$. By the proof of Theorem~\ref{thm:colored_tournament} for $n = 3$, the construction in Subsection~\ref{subsec:D3} produces infinitely many $(T, \tilde{\varphi})$-irregular totally $\mathcal{C}$-colored oriented graphs $(D_3(T, p), \chi)$ of pairwise distinct orders. Replacing every arc with an undirected edge of the same color in each of these graphs yields infinitely many pairwise non-isomorphic totally $\mathcal{C}$-colored undirected graphs~$(G_3, \chi)$ that are $(K_3, \varphi)$-irregular by the exact same argument as in the proof of Theorem~\ref{thm:colored_Kn} for $n \ge 4$.
\end{proof}

\section{Concluding remarks and open problems} \label{sec:concluding}

Extending our results to arbitrary graphs and oriented graphs leads to the following general problem.

\begin{problem}\label{prob:classification}
	Let $\mathcal{C}$ be a color palette. Characterize all totally $\mathcal{C}$-colored finite undirected or oriented graphs~$(F, \varphi)$ of order at least~$3$ that admit infinitely many pairwise non-isomorphic $(F, \varphi)$-irregular totally $\mathcal{C}$-colored graphs of the same type as~$F$. In particular, does this hold whenever:
	\begin{enumerate}
		\item $F$ is a connected undirected graph of order at least~$3$;
		\item $F$ is a disconnected undirected graph with $|E(F)| \ge 2$; or
		\item $F$ is a weakly connected oriented graph of order at least~$3$?
	\end{enumerate}
\end{problem}

As noted earlier, the constructions in our proofs of Theorems~\ref{thm:colored_Kn} and~\ref{thm:colored_tournament} use only colors already present in~$\varphi$. Studying Problem~\ref{prob:classification} under this strict palette constraint---forbidding auxiliary colors outside the image of~$\varphi$---is of particular interest.
\smallskip

Finally, it is natural to consider \emph{induced} or \emph{rooted} variants of $(F, \varphi)$-irregularity, motivated by the recent study of induced and rooted $F$-irregularity for uncolored paths in~\cite{DovzhenokInduced2026, Dovzhenok2026_roots}, respectively.

\end{document}